\documentclass[reqno]{amsart}
\usepackage{amssymb,mathtools,booktabs,enumitem}
\usepackage[x11names]{xcolor}
\usepackage{hyperref}
\numberwithin{equation}{section}
\allowdisplaybreaks[4]
\theoremstyle{plain}
\newtheorem{theorem}{Theorem}[section]
\newtheorem{proposition}[theorem]{Proposition}
\newtheorem{corollary}[theorem]{Corollary}
\newtheorem{lemma}[theorem]{Lemma}
\theoremstyle{remark}
\newtheorem{remark}[theorem]{Remark}

\usepackage[nameinlink,capitalise,noabbrev]{cleveref}

\hypersetup{
  colorlinks=true,
  linkcolor=blue,
  citecolor=blue,
  urlcolor=blue,
  breaklinks=true
}

\newcommand{\R}{\mathbb R}
\newcommand{\C}{\mathbb C}
\newcommand{\Z}{\mathbb Z}
\newcommand{\E}{\mathbb E}
\newcommand{\ba}{\mathbf a}
\newcommand{\conv}{\operatorname{conv}}

\begin{document}

\title[Centered Bernoulli--Barnes coordinates and Reeve signs]
{Centered Bernoulli--Barnes Coordinates and Sign Transitions for Higher-Dimensional Reeve Simplices}

\author[D. Lim]{Dongkyu Lim}
\address{Department of Mathematics Education, Gyeongkuk National University, Andong 36729, Republic of Korea}
\email{dklim@gknu.ac.kr}
\author[A. Bayad]{Abdelmejid Bayad}
\address{Universit\'e Paris-Saclay, LaMME, CNRS UMR 8071, France}
\email{abdelmejid.bayad@univ-evry.fr}

\begin{abstract}
We study the sign structure of Ehrhart coefficients in the higher-dimensional Reeve family. For the simplices $R_{d,q}$, a direct fundamental-parallelepiped analysis yields the exact residue-class decomposition $L_{R_{d,q}}(t)=qP_d(t)+\Psi_{d,a}(t)$, where the correction depends only on $q\bmod(d-2)$. We prove $P_d(-t)=(-1)^dP_d(t)$ and show that, after parity-forced zeros and at most one additional zero are omitted, the remaining coefficients of $P_d$ have exactly one transition from negative to positive. The proof uses an elementary-symmetric factorization and Newton inequalities, and the initial negative block is unbounded with the dimension. We also give a complementary local-to-global interpretation by recasting the analytic factors in Robins's vertex formula in centered Bernoulli--Barnes coordinates, separating positive local moments from the signed geometric terms and inter-vertex cancellation governing the global coefficients.
\end{abstract}

\maketitle

\section{Introduction}\label{sec:intro}

For a $d$-dimensional lattice polytope $P$, the Ehrhart polynomial
\[
 L_P(t)=\#(tP\cap\Z^d),\qquad t\in\Z_{\ge0},
\]
has positive leading coefficient and constant term $1$, but its intermediate coefficients need not be positive \cite[Ch.~3]{BeckRobins2015}.  Reeve tetrahedra provide the classical three-dimensional example: for
\[
R_{3,q}=\conv\{0,e_1,e_2,e_1+e_2+qe_3\},
\]
one has
\begin{equation}\label{eq:reeve3-intro}
 L_{R_{3,q}}(t)=\frac q6t^3+t^2+\frac{12-q}{6}t+1,
\end{equation}
so the linear coefficient becomes negative precisely when $q\ge13$; see, for example, \cite{BeckRobins2015,Liu2019}.  More recent work has shown that much more general sign patterns can occur for Ehrhart polynomials \cite{HibiHigashitaniTsuchiyaYoshida2019,LiuTaoXin2026}.  In particular, Hibi et al.\ demonstrated that for each dimension $d\ge4$ there exists an integral convex polytope of dimension $d$ such that each of the coefficients of $n, n^2, \ldots, n^{d-2}$ of its Ehrhart polynomial is negative \cite{HibiHigashitaniTsuchiyaYoshida2019}.  For a recent survey of examples and counterexamples, see \cite{FerroniHigashitani2024}.  Our purpose here is different: inside one fixed and elementary Reeve-type family, we show that the coefficients obey a rigid one-switch law while the negative block nevertheless becomes arbitrarily long with the dimension.  We also determine the exact residue-class arithmetic governing the finite-$q$ deviations from this sign profile.

The contrast with general realizability constructions is structural.  In the family $R_{d,q}$, the fundamental parallelepiped is indexed by a single parameter $r$, and the nontrivial arithmetic is carried by the single floor sequence $\lfloor(d-2)r/q\rfloor$.  Thus the different Ehrhart coefficients are not independently adjustable: they are coupled through the same residue distribution and, after the vertex contributions are summed, through the same slope polynomial $P_d$.  This common arithmetic constraint is the source of the rigidity proved below.  In particular, the one-switch law is not merely another realization result; it explains why this Reeve family is substantially more restrictive than general constructions with prescribed sign patterns.

The Bernoulli--Barnes analysis provides a complementary local-to-global viewpoint.  Barnes's multiple zeta and gamma framework goes back to \cite{Barnes1904}, while Bernoulli--Barnes polynomials occur explicitly in special values of Barnes zeta functions \cite{BayadBeck2014}.  Robins expressed Ehrhart quasi-polynomials through Barnes polynomials and discrete moments \cite{Robins2026}.  We show that centering the Bernoulli--Barnes factors converts their analytic coefficients into alternating positive moments.  Substitution into Robins's formula yields a centered vertex formula for rational simple polytopes that separates positive local analytic data from signed denominators, centered displacements, and inter-vertex cancellation.  For the Reeve family, Section~\ref{sec:reeve-centered-bridge} makes this cancellation explicit, while the independent fundamental-parallelepiped analysis of Section~\ref{sec:residue} supplies the residue-class decomposition used in the sign theorem.

For $d\ge3$ and $q\ge1$, set
\begin{equation}\label{eq:Rdq-intro}
 R_{d,q}:=\conv\{0,e_1,\ldots,e_{d-1},e_1+\cdots+e_{d-1}+qe_d\}.
\end{equation}
For $d=3$, this is the classical Reeve tetrahedron \cite{Reeve1957}.  The family $R_{d,q}$ is exactly the subfamily of the $\Delta(0,\mathbf q)$ framework of Liu, Tao, and Xin \cite{LiuTaoXin2026} for which $q_1=\cdots=q_{d-1}=1$ and $n=q$; we denote it by $\Delta(0,1^{d-1};q)$.  Since the floor structure is the arithmetic input below, Proposition~\ref{prop:hstar} gives a direct, self-contained fundamental-parallelepiped derivation.

The arithmetic input is an exact residue-class law.  Let $m=d-2$, and write
\[
 q=m\ell+a,\qquad 0\le a<m.
\]
Then
\begin{equation}\label{eq:residue-intro}
 L_{R_{d,q}}(t)=qP_d(t)+\Psi_{d,a}(t),
\end{equation}
where the correction polynomial depends only on $a=q\bmod(d-2)$.  In particular, every Ehrhart coefficient is an affine function of $q$ on each residue class modulo $d-2$.  The common slope is
\begin{equation}\label{eq:Pd-intro}
 P_d(t)=\frac1{d-2}\sum_{r=1}^{d-2}\binom{t+r}{d}.
\end{equation}
The finitely many correction polynomials account for the finite-$q$ arithmetic, whereas the eventual signs are determined by $P_d$.

The slope polynomial has a rigid sign structure.  A hockey-stick identity gives
\begin{equation}\label{eq:hockey-intro}
 (d-2)P_d(t)=\binom{t+d-1}{d+1}-\binom{t+1}{d+1},
\end{equation}
from which
\[
 P_d(-t)=(-1)^dP_d(t).
\]
Moreover, after multiplication by a positive constant, $P_d$ factors as $t(t^2-1)$ times a polynomial in $t^2$ when $d$ is odd, and as $t^2(t^2-1)$ times a polynomial in $t^2$ when $d$ is even.  The remaining coefficients are elementary symmetric functions of $2,3,\ldots,d-1$ and form a strictly log-concave sequence.  This produces a rigid sign law: after the parity-forced zero coefficients are omitted, the coefficients of $P_d$ have exactly one transition from negative to positive.

The main result is as follows.

\begin{theorem}\label{thm:main}
Let $d\ge3$, and consider $R_{d,q}$ from \eqref{eq:Rdq-intro} for $q\ge1$.
\begin{enumerate}[label=\textup{(\roman*)},leftmargin=2.4em]
\item The slope polynomial satisfies $P_d(-t)=(-1)^dP_d(t)$.  After the parity-forced zero coefficients are omitted, and after omission of at most one additional zero, its remaining coefficients form an initial negative block followed by a positive block.  Thus, among the nonzero parity-allowed coefficients, there is exactly one transition from negative to positive.
\item For every $N\ge1$, all sufficiently large dimensions $d$ have at least $N$ negative coefficients in $P_d$.  Consequently, for every such $d$, the Ehrhart polynomial $L_{R_{d,q}}$ has at least $N$ negative coefficients for all sufficiently large $q$.
\item For fixed $d$, the Ehrhart polynomial is affine in $q$ on each residue class modulo $d-2$, as in \eqref{eq:residue-intro}; the unscaled error $L_{R_{d,q}}-qP_d$ is periodic in $q$ with period dividing $d-2$.
\end{enumerate}
\end{theorem}

Liu, Tao, and Xin \cite{LiuTaoXin2026} have shown that for every $d\ge3$ and every prescribed subset of degrees $\{i_1,\ldots,i_k\}\subseteq\{1,\ldots,d-2\}$, there exists a $d$-dimensional integral polytope whose Ehrhart polynomial has negative coefficients exactly in those degrees.  Thus the general sign-pattern realizability problem is completely solved.  Our purpose is different: we analyze the rigid one-parameter family $R_{d,q}$, for which the coefficients satisfy an exact residue-class law and a one-switch sign structure.  The interest is therefore not the mere existence of negative coefficients, but the arithmetically constrained manner in which they occur.

\section{Centered Bernoulli--Barnes coordinates in Ehrhart theory}\label{sec:centered}

We first center the Bernoulli--Barnes factors in Robins's vertex formula.  The resulting coefficients are positive moments; their role in the Reeve vertex sum is described in \cref{sec:reeve-centered-bridge}.

Let $\ba=(a_1,\ldots,a_d)\in(\R\setminus\{0\})^d$, and define
\[
 A=a_1+\cdots+a_d,\qquad D(\ba)=\prod_{j=1}^d a_j.
\]
The Bernoulli--Barnes polynomials are defined by
\begin{equation}\label{eq:BB-def}
 \frac{z^d e^{xz}}{\prod_{j=1}^d(e^{a_jz}-1)}
 =\sum_{n\ge0}B_n(x;\ba)\frac{z^n}{n!}.
\end{equation}
At the reflection point $A/2$, define
\[
 \mathcal C_n(\ba):=D(\ba)B_n(A/2;\ba).
\]
Then
\begin{equation}\label{eq:center-product}
 \Phi_{\ba}(z):=\sum_{n\ge0}\mathcal C_n(\ba)\frac{z^n}{n!}
 =\prod_{j=1}^d\frac{a_jz}{2\sinh(a_jz/2)}.
\end{equation}
Euler's product for $\sinh$ gives, for $y\ge0$,
\begin{equation}\label{eq:laplace}
 \Phi_{\ba}(\sqrt y)
 =\prod_{j=1}^d\prod_{k\ge1}
 \left(1+\frac{a_j^2y}{4\pi^2k^2}\right)^{-1}
 =\E[e^{-yX_{\ba}}],
\end{equation}
where
\begin{equation}\label{eq:X}
 X_{\ba}:=\sum_{j=1}^d\sum_{k\ge1}
 \frac{a_j^2}{4\pi^2k^2}E_{j,k}
\end{equation}
and the $E_{j,k}$ are independent standard exponential random variables.  The series in \eqref{eq:X} converges almost surely and in $L^1$, since its expectation is finite.  If
$M_n(\ba)=\E[X_{\ba}^n]$, coefficient comparison yields
\begin{equation}\label{eq:Cmoment}
 \mathcal C_{2n}(\ba)=(-1)^n\frac{(2n)!}{n!}M_n(|\ba|),
 \qquad \mathcal C_{2n+1}(\ba)=0.
\end{equation}
In particular,
\[
 \frac{n!}{(2n)!}\,|\mathcal C_{2n}(\ba)|=M_n(|\ba|)>0.
\]
This positive-moment representation will be specialized to the Reeve vertex cones in \cref{sec:reeve-centered-bridge}, where it makes the separation between local analytic data and global signed cancellation explicit.

\begin{proposition}\label{prop:centered-appell}
For every $N\ge0$ and $x\in\C$,
\begin{equation}\label{eq:centered-appell}
 D(\ba)B_N(x;\ba)
 =\sum_{r=0}^{\lfloor N/2\rfloor}
 \binom{N}{2r}(-1)^r\frac{(2r)!}{r!}M_r(|\ba|)
 \left(x-\frac A2\right)^{N-2r}.
\end{equation}
\end{proposition}

\begin{proof}
From \eqref{eq:BB-def} and \eqref{eq:center-product},
\[
 D(\ba)\frac{z^de^{xz}}{\prod_j(e^{a_jz}-1)}
 =e^{(x-A/2)z}\Phi_{\ba}(z).
\]
Multiply the two power series and use \eqref{eq:Cmoment}.
\end{proof}

We now insert this expansion into the vertex formula of Robins \cite{Robins2026}.  Let $P\subset\R^d$ be a rational simple polytope.  At a vertex $v$, let $w_1(v),\ldots,w_d(v)$ be the primitive edge directions and let $z\in\R^d$ be a generic real vector in the sense of that formula.  Define
\[
 a_v=(\langle w_1(v),z\rangle,\ldots,\langle w_d(v),z\rangle),
 \quad A_v=\sum_{j=1}^d\langle w_j(v),z\rangle,
 \quad D_v=\prod_{j=1}^d\langle w_j(v),z\rangle,
\]
and
\[
 \xi_v(t;z):=t\langle v,z\rangle-\frac{A_v}{2}.
\]
If $\Pi_v$ is the corresponding half-open vertex parallelepiped, write
\[
 \mu_r(v,t;z):=
 \sum_{p\in\Z^d-tv\, (\mathrm{mod}\,\Pi_v)}\langle p,z\rangle^r,
\]
following the discrete-moment convention in \cite{Robins2026}.

\begin{proposition}\label{prop:centered-ehrhart}
For every $t>0$ and every generic real vector $z\in\R^d$ in the domain of Robins's vertex formula,
\begin{align}
 L_P(t)
 &=\frac{(-1)^d}{d!}
 \sum_{v\in V(P)}\frac1{D_v}
 \sum_{k=0}^d\binom dk\mu_{d-k}(v,t;z)\notag\\
 &\quad\times
 \sum_{r=0}^{\lfloor k/2\rfloor}
 \binom{k}{2r}(-1)^r\frac{(2r)!}{r!}
 M_r(|a_v|)\,\xi_v(t;z)^{k-2r}.
 \label{eq:centered-ehrhart}
\end{align}
\end{proposition}

\begin{proof}
Robins's formula writes $L_P(t)$ as a vertex sum whose analytic factor is
$B_k(t\langle v,z\rangle;a_v)$.  Apply
Proposition~\ref{prop:centered-appell} at each vertex and use $D(a_v)=D_v$.
\end{proof}

\begin{remark}\label{rem:local-global}
Formula \eqref{eq:centered-ehrhart} makes the local/global distinction explicit.  The positivity of the moments $M_r(|a_v|)$ at each vertex does not imply positivity of the Ehrhart coefficients.  The global coefficients also depend on $(-1)^r$, the signed denominators $D_v^{-1}$, the centered displacements $\xi_v$, the discrete moments, and cancellation between vertices.  Together with the alternating signs intrinsic to the centered Bernoulli--Barnes expansion, these global interactions can produce negative coefficients.  The Reeve family below gives an exact arithmetic model of this phenomenon: \cref{sec:reeve-centered-bridge} makes the vertex cancellation explicit, while the subsequent sign analysis shows that low-degree coefficients eventually become negative in every dimension and that the number of negative coefficients is unbounded with $d$.
\end{remark}

\section{Reeve simplices and the residue-class law}\label{sec:residue}

We begin from the standard $h^*$-description.  For a $d$-dimensional lattice polytope $P$, write
\[
 \sum_{t\ge0}L_P(t)u^t=\frac{h_P^*(u)}{(1-u)^{d+1}},
 \qquad
 L_P(t)=\sum_{j=0}^d h_j^*(P)\binom{t+d-j}{d}.
\]

\begin{proposition}\label{prop:hstar}
For $d\ge3$ and $q\ge1$,
\begin{equation}\label{eq:hstar-general}
 h^*_{R_{d,q}}(u)
 =1+\sum_{r=1}^{q-1}
 u^{\,d-1-\left\lfloor (d-2)r/q\right\rfloor}.
\end{equation}
Consequently,
\begin{equation}\label{eq:ehrhart-general}
 L_{R_{d,q}}(t)
 =\binom{t+d}{d}
 +\sum_{r=1}^{q-1}
 \binom{t+1+\left\lfloor (d-2)r/q\right\rfloor}{d}.
\end{equation}
\end{proposition}

\begin{proof}
We give a direct fundamental-parallelepiped argument, both for self-containment and because the resulting floor sequence is the arithmetic input used below.  The homogenized cone over $R_{d,q}$ has normalized volume $q$, and its fundamental parallelepiped contains $q$ lattice points indexed by $r=0,1,\ldots,q-1$.  For $r>0$, choose the coefficient of the last vertex to be $r/q$.  Integrality in the first $d-1$ coordinates forces the coefficients of $e_1,\ldots,e_{d-1}$ to be $1-r/q$.  Before the coefficient of the origin is chosen, the height equals
\[
 (d-1)\left(1-\frac rq\right)+\frac rq
 =d-1-\frac{(d-2)r}{q}.
\]
The unique coefficient of the origin in $[0,1)$ that makes the height integral gives the height
\[
 d-1-\left\lfloor\frac{(d-2)r}{q}\right\rfloor.
\]
The point $r=0$ contributes the constant term $1$, proving \eqref{eq:hstar-general}.  The standard $h^*$-to-Ehrhart relation then gives \eqref{eq:ehrhart-general}.
\end{proof}

The floor distribution in \eqref{eq:ehrhart-general} is elementary but arithmetically rigid.

\begin{theorem}\label{thm:residue-law}
Let $m=d-2$, and write
\[
 q=m\ell+a,\qquad 0\le a<m.
\]
For $0\le s<m$, define
\begin{equation}\label{eq:epsilon}
 \varepsilon_s(a)
 :=\left\lceil\frac{(s+1)a}{m}\right\rceil
  -\left\lceil\frac{sa}{m}\right\rceil.
\end{equation}
The quantity $\varepsilon_s(a)\in\{0,1\}$ records the one-step residue correction in the number of indices falling into the $s$th floor interval.  Equivalently, it is the increment of the ceiling sequence $\lceil sa/m\rceil$; in particular,
$\sum_{s=0}^{m-1}\varepsilon_s(a)=a$.
Then
\[
 N_s(q):=\#\left\{1\le r\le q-1:
 \left\lfloor\frac{mr}{q}\right\rfloor=s\right\}
\]
satisfies
\begin{equation}\label{eq:Ns}
 N_s(q)=\ell+\varepsilon_s(a)-\mathbf 1_{\{s=0\}}.
\end{equation}
Consequently,
\begin{equation}\label{eq:residue-law}
 L_{R_{d,q}}(t)=qP_d(t)+\Psi_{d,a}(t),
\end{equation}
where
\begin{equation}\label{eq:Pd}
 P_d(t):=\frac1m\sum_{s=0}^{m-1}\binom{t+1+s}{d}
       =\frac1{d-2}\sum_{r=1}^{d-2}\binom{t+r}{d},
\end{equation}
and
\begin{equation}\label{eq:Psi-da}
 \Psi_{d,a}(t)
 :=\binom{t+d}{d}-aP_d(t)
 +\sum_{s=0}^{m-1}
 \bigl(\varepsilon_s(a)-\mathbf 1_{\{s=0\}}\bigr)
 \binom{t+1+s}{d}.
\end{equation}
In particular, every coefficient of $L_{R_{d,q}}(t)$ is affine in $q$ on each residue class modulo $d-2$.
\end{theorem}

\begin{proof}
The condition $\lfloor mr/q\rfloor=s$ is equivalent to
\[
 \frac{sq}{m}\le r<\frac{(s+1)q}{m}.
\]
For $s=0$ one must exclude $r=0$.  Hence
\[
 N_s(q)=
 \left\lceil\frac{(s+1)q}{m}\right\rceil
 -\left\lceil\frac{sq}{m}\right\rceil
 -\mathbf 1_{\{s=0\}}.
\]
Substituting $q=m\ell+a$ gives \eqref{eq:Ns}.  Grouping the terms of \eqref{eq:ehrhart-general} according to the value of the floor yields
\[
 L_{R_{d,q}}(t)
 =\binom{t+d}{d}
 +\sum_{s=0}^{m-1}N_s(q)\binom{t+1+s}{d}.
\]
Now $m\ell=q-a$, so \eqref{eq:residue-law}--\eqref{eq:Psi-da} follow.
\end{proof}

\begin{corollary}\label{cor:q-limit}
For every fixed $d\ge3$,
\begin{equation}\label{eq:q-limit}
 \frac1qL_{R_{d,q}}(t)\longrightarrow P_d(t)
\end{equation}
coefficientwise as $q\to\infty$.  More precisely, for each fixed degree $k\ge0$,
\[
 [t^k]\left(\frac1qL_{R_{d,q}}(t)-P_d(t)\right)=O_{d,k}(q^{-1}),
\]
and $L_{R_{d,q}}-qP_d$ is periodic in $q$ with period dividing $d-2$.
\end{corollary}

\begin{proof}
If $a\equiv q\pmod{d-2}$, then \eqref{eq:residue-law} gives
\[
 [t^k]\left(\frac1qL_{R_{d,q}}-P_d\right)
 =\frac1q[t^k]\Psi_{d,a}.
\]
For fixed $d$ and $k$, the finitely many numbers $[t^k]\Psi_{d,a}$ are uniformly bounded as $0\le a<d-2$, which gives the stated $O_{d,k}(q^{-1})$ bound.  The periodicity assertion follows from the same finite-family description.
\end{proof}

\section{Sign structure and arithmetic consequences}\label{sec:signs}

Before turning to the sign structure of $P_d$, we first make explicit the local-to-global connection suggested by the centered Bernoulli--Barnes formulation.

\subsection{Centered vertex data and the local-to-global bridge}\label{sec:reeve-centered-bridge}

We next specialize the centered formula to $R_{d,q}$.  The same floor data that govern the residue classes appear in the local moments.  In the corresponding Brion expansion, the vertex sum is regular at $\lambda=0$, and its constant term is independent of the auxiliary vector $z$ and recovers the global Ehrhart polynomial; the independent residue-class formula then identifies its decomposition into $P_d$ and $\Psi_{d,a}$.

The calculation has four steps.  First we list the edge forms, signed denominators, and centered displacements for the three vertex types.  Second we choose explicit lattice representatives in the corresponding half-open parallelepipeds; this is where the floor sequence $\lfloor (d-2)r/q\rfloor$ enters.  Third we package the discrete moments into exponential numerators $\mathcal N_v$.  Finally Brion's identity sums the vertex terms: although the individual terms have poles at $\lambda=0$, these pole contributions cancel in the full vertex sum, and taking the constant term at $\lambda=0$ yields an expression independent of the auxiliary vector $z$, namely the global Ehrhart polynomial.  We then combine this vertex identity with the independent residue-class formula of Section~\ref{sec:residue} to identify the decomposition $qP_d+\Psi_{d,a}$.  The pole cancellation is therefore the key local-to-global mechanism, while the residue-class grouping identifies the common slope and the finite-$q$ correction.

Throughout this subsection, set $m:=d-2$ and put
\[
 u:=e_1+\cdots+e_{d-1}+qe_d,\qquad
 Z:=z_1+\cdots+z_{d-1},\qquad
 S:=\langle u,z\rangle=Z+qz_d.
\]
Write the vertices as $v_0=0$, $v_i=e_i$ for $1\le i\le d-1$, and $v_d=u$.  Choose the primitive edge directions
\[
 \begin{aligned}
  v_0:&\quad e_1,\ldots,e_{d-1},u,\\
  v_i:&\quad -e_i,\ \{e_j-e_i:j\ne i\},\ u-e_i,\\
  v_d:&\quad -u,\ e_1-u,\ldots,e_{d-1}-u.
 \end{aligned}
\]
Then the local vectors $a_v$, the signed products $D_v$, and the centered displacements $\xi_v$ in \eqref{eq:centered-ehrhart} are
\[
\begin{aligned}
 a_{v_0}&=(z_1,\ldots,z_{d-1},S),\\
 D_{v_0}&=\Bigl(\prod_{j=1}^{d-1}z_j\Bigr)S,
 &\qquad \xi_{v_0}(t;z)&=-\frac{Z+S}{2},
\end{aligned}
\]
\[
\begin{aligned}
 a_{v_i}&=\bigl(-z_i,(z_j-z_i)_{j\ne i},S-z_i\bigr),\\
 D_{v_i}&=(-z_i)\Bigl(\prod_{j\ne i}(z_j-z_i)\Bigr)(S-z_i),
 &\qquad \xi_{v_i}(t;z)&=t z_i-\frac{Z+S-(d+1)z_i}{2},
\end{aligned}
\]
and
\[
\begin{aligned}
 a_{v_d}&=(-S,z_1-S,\ldots,z_{d-1}-S),\\
 D_{v_d}&=(-S)\prod_{j=1}^{d-1}(z_j-S),
 &\qquad \xi_{v_d}(t;z)&=tS-\frac{Z-dS}{2}.
\end{aligned}
\]
Thus the quantities $M_r(|a_v|)$ in \eqref{eq:centered-ehrhart} are positive local functions of the displayed edge forms, whereas the signs and poles are carried by $(-1)^r$, $D_v^{-1}$, and the centered displacements.  For reference, the vertex data are summarized in Table~\ref{tab:vertex-data}.

\begin{table}[ht]
\centering
\small
\begin{tabular}{c p{0.27\textwidth} p{0.30\textwidth} p{0.23\textwidth}}
\toprule
vertex & edge forms $a_v$ & signed product $D_v$ & center $\xi_v$ \\
\midrule
$v_0$ & $z_1,\ldots,z_{d-1},S$ & $(\prod_{j=1}^{d-1}z_j)S$ & $-(Z+S)/2$ \\
$v_i$ & $-z_i$, $z_j-z_i$ $(j\ne i)$, $S-z_i$ & $(-z_i)(\prod_{j\ne i}(z_j-z_i))(S-z_i)$ & $tz_i-\{Z+S-(d+1)z_i\}/2$ \\
$v_d$ & $-S,z_1-S,\ldots,z_{d-1}-S$ & $(-S)\prod_{j=1}^{d-1}(z_j-S)$ & $tS-(Z-dS)/2$ \\
\bottomrule
\end{tabular}
\caption{The three vertex types in the centered Reeve calculation.  The signed products carry the local poles, while the absolute edge forms determine the positive moments $M_r(|a_v|)$.}
\label{tab:vertex-data}
\end{table}

The discrete moments have an equally explicit description.  Since the vertices are integral, for integer $t$ one has $\mathbb Z^d-tv=\mathbb Z^d$, so the lattice flow in each vertex parallelepiped is independent of $t$.  Each vertex cone has index $q$.  For $1\le r\le q-1$ one may choose the following representatives, together with $0$:
\[
 p_{0,r}=(1,\ldots,1,r),
\]
\[
 p_{i,r}=(1,\ldots,1,
 \underbrace{\lfloor mr/q\rfloor-m}_{i\text{th coordinate}},
 1,\ldots,1,r),
\]
and, with $h_r:=\lceil mr/q\rceil$,
\[
 p_{d,r}=(-h_r,\ldots,-h_r,-qh_r-r).
\]
Indeed, these arise by taking the coefficient $r/q$ on the unique edge with nonzero last coordinate at $v_0$ and $v_i$, and by taking coefficients $r/q$ on the edges $e_j-u$ and $h_r-mr/q$ on the edge $-u$ at $v_d$.  Hence, for every $n\ge1$,
\[
\begin{aligned}
 \mu_n(v_0,t;z)
 &=\sum_{r=1}^{q-1}(Z+rz_d)^n,\\
 \mu_n(v_i,t;z)
 &=\sum_{r=1}^{q-1}
 \left(Z+rz_d+
 \bigl(\lfloor mr/q\rfloor-(m+1)\bigr)z_i\right)^n,\\
 \mu_n(v_d,t;z)
 &=\sum_{r=1}^{q-1}(-h_rS-rz_d)^n,
\end{aligned}
\]
while $\mu_0(v,t;z)=q$ at every vertex.  In particular, the same floor distribution $\lfloor mr/q\rfloor$ that appears in Proposition~\ref{prop:hstar} is already present in the local discrete moments.

Let
\[
 \mathcal N_v(\lambda;z)
 :=\sum_{p\in\Pi_v\cap\mathbb Z^d}e^{\lambda\langle p,z\rangle}.
\]
The formulas above give
\[
\begin{aligned}
 \mathcal N_{v_0}(\lambda;z)
 &=1+\sum_{r=1}^{q-1}e^{\lambda(Z+rz_d)},\\
 \mathcal N_{v_i}(\lambda;z)
 &=1+\sum_{r=1}^{q-1}
 e^{\lambda\{Z+rz_d+(\lfloor mr/q\rfloor-(m+1))z_i\}},\\
 \mathcal N_{v_d}(\lambda;z)
 &=1+\sum_{r=1}^{q-1}e^{-\lambda(h_rS+rz_d)}.
\end{aligned}
\]
In particular,
$\partial_\lambda^n\mathcal N_v(0;z)=\mu_n(v,t;z)$ for integer $t$.
\begin{samepage}
At the level of integer-point transforms, Brion's identity \cite{Brion1995,BrionXUPS1995} therefore takes the completely explicit form
\begin{align*}
 \sigma_{tR_{d,q}}(\lambda z)
 &=\frac{\mathcal N_{v_0}(\lambda;z)}
 {\prod_{j=1}^{d-1}(1-e^{\lambda z_j})(1-e^{\lambda S})}\\
 &\quad+\sum_{i=1}^{d-1}
 \frac{e^{t\lambda z_i}\mathcal N_{v_i}(\lambda;z)}
 {(1-e^{-\lambda z_i})
  \prod_{j\ne i}(1-e^{\lambda(z_j-z_i)})
  (1-e^{\lambda(S-z_i)})}\\
 &\quad+
 \frac{e^{t\lambda S}\mathcal N_{v_d}(\lambda;z)}
 {(1-e^{-\lambda S})
  \prod_{j=1}^{d-1}(1-e^{\lambda(z_j-S)})}.
\end{align*}
\end{samepage}
Each term on the right has a pole at $\lambda=0$, whereas the left-hand side is the finite exponential sum
$\sum_{p\in tR_{d,q}\cap\mathbb Z^d}e^{\lambda\langle p,z\rangle}$.
Thus all pole terms, and hence all dependence on the auxiliary denominators, cancel globally between the vertices.  Expanding the local denominators at $\lambda=0$ is exactly Robins's Barnes-polynomial expansion; applying Proposition~\ref{prop:centered-appell} then rewrites those local Taylor coefficients in terms of the positive moments $M_r(|a_v|)$ and the centered displacements $\xi_v$.  Consequently, if $\mathcal V_v(t;z)$ denotes the $v$-summand in \eqref{eq:centered-ehrhart}, including $(-1)^d/d!$, taking the constant term at $\lambda=0$ gives
\[
 \sum_{v\in V(R_{d,q})}\mathcal V_v(t;z)=L_{R_{d,q}}(t).
\]
Proposition~\ref{prop:hstar} independently identifies the same polynomial as
\[
 L_{R_{d,q}}(t)
 =\binom{t+d}{d}
  +\sum_{r=1}^{q-1}
   \binom{t+1+\lfloor mr/q\rfloor}{d}.
\]
This exhibits the required local-to-global bridge without suppressing the vertex cancellation: the floor data already occur in the local numerators $\mathcal N_{v_i}$, while Brion's sum cancels the $z$-dependent poles and leaves the global Ehrhart polynomial.

To identify its dependence on $q$, we now use the independent formula above and group the indices $r$ by $s=\lfloor mr/q\rfloor$.  Using \eqref{eq:Ns},
\[
\begin{aligned}
 \sum_{v}\mathcal V_v(t;z)
 &=\binom{t+d}{d}
   +\sum_{s=0}^{m-1}N_s(q)\binom{t+1+s}{d}\\
 &=qP_d(t)+\Psi_{d,a}(t),\qquad q=m\ell+a.
\end{aligned}
\]
Comparison with Proposition~\ref{prop:hstar} identifies $P_d$ as the common linear-in-$q$ part and $\Psi_{d,a}$ as one of the finitely many residue-class corrections for fixed $d$.  Thus the centered vertex formula recovers the global Ehrhart polynomial, and the independent fundamental-parallelepiped computation supplies the exact residue-class decomposition.  The remaining sign question is therefore the coefficient structure of $P_d$.

\begin{proposition}\label{prop:profile-parity}
The polynomial $P_d$ satisfies
\begin{equation}\label{eq:hockey}
 (d-2)P_d(t)
 =\binom{t+d-1}{d+1}-\binom{t+1}{d+1}
\end{equation}
and
\begin{equation}\label{eq:profile-parity}
 P_d(-t)=(-1)^dP_d(t).
\end{equation}
Thus $P_d$ contains only odd powers when $d$ is odd and only even powers when $d$ is even.
\end{proposition}

\begin{proof}
Summing \eqref{eq:Pd} by the polynomial hockey-stick identity gives \eqref{eq:hockey}.  For the parity, use
\[
 \binom{-t+r}{d}=(-1)^d\binom{t+d-r-1}{d}
\]
and reindex $r\mapsto d-r-1$ in \eqref{eq:Pd}.
\end{proof}

The first parity-allowed coefficient is always negative.

\begin{theorem}\label{thm:sign-transition}
Fix $d\ge3$.
\begin{enumerate}[label=\textup{(\roman*)},leftmargin=2.4em]
\item If $d$ is odd, then
\begin{equation}\label{eq:odd-coeff}
 [t]P_d(t)=-\frac{2}{d(d+1)(d-2)}<0.
\end{equation}
Consequently, the linear coefficient of $L_{R_{d,q}}(t)$ is negative for all sufficiently large $q$.
\item If $d$ is even, then $[t]P_d(t)=0$ and
\begin{equation}\label{eq:even-coeff}
 [t^2]P_d(t)
 =\frac{2(1-H_{d-1})}{d(d+1)(d-2)}<0.
\end{equation}
Consequently, the quadratic coefficient of $L_{R_{d,q}}(t)$ is negative for all sufficiently large $q$.
\end{enumerate}
In particular, the family $R_{d,q}$ eventually fails Ehrhart positivity in every dimension $d\ge3$.
\end{theorem}

\begin{proof}
Set $S_d(t):=(d-2)P_d(t)$.  From \eqref{eq:hockey},
\[
 S_d(t)=\binom{t+d-1}{d+1}-\binom{t}{d+1}-\binom{t}{d}.
\]
The elementary expansions at $t=0$ are
\begin{equation}\label{eq:binom-low}
 [t]\binom{t}{m}=\frac{(-1)^{m-1}}m,
 \qquad
 [t^2]\binom{t}{m}=\frac{(-1)^m}{m}H_{m-1},
\end{equation}
and
\begin{equation}\label{eq:shifted-low}
 [t]\binom{t+d-1}{d+1}=-\frac1{d(d+1)},
 \qquad
 [t^2]\binom{t+d-1}{d+1}
 =-\frac{H_{d-1}-1}{d(d+1)}.
\end{equation}
If $d$ is odd, substituting the linear terms gives
\[
 [t]S_d(t)=-\frac{2}{d(d+1)},
\]
which proves \eqref{eq:odd-coeff}.  If $d$ is even, the linear terms cancel.  Using $H_d=H_{d-1}+1/d$ in the quadratic terms gives
\[
 [t^2]S_d(t)=\frac{2(1-H_{d-1})}{d(d+1)},
\]
which proves \eqref{eq:even-coeff}.  The eventual sign statements follow from Corollary~\ref{cor:q-limit}.
\end{proof}

The low-degree result is only the first manifestation of a stronger rigidity phenomenon.  The factor $(t^2-1)$ in the identity below turns a positive elementary-symmetric sequence into successive differences; Newton inequalities then control how often those differences can change sign.  Let
\[
 E_k^{(d)}:=e_k(2,3,\ldots,d-1),\qquad E_0^{(d)}:=1,
\]
where $e_k$ denotes the $k$th elementary symmetric polynomial.

\begin{theorem}\label{thm:one-switch}
Let
\[
 C_d:=\frac{(d-2)(d+1)!}{2}.
\]
If $d$ is odd, let $r=(d-3)/2$ and define
\[
 b_j^{(d)}:=E_{d-2-2j}^{(d)},\qquad 0\le j\le r.
\]
Then
\begin{equation}\label{eq:odd-factorization}
 C_dP_d(t)
 =t(t^2-1)\sum_{j=0}^{r}b_j^{(d)}t^{2j}.
\end{equation}
If $d$ is even, let $r=(d-4)/2$ and define
\[
 b_j^{(d)}:=E_{d-3-2j}^{(d)},\qquad 0\le j\le r.
\]
Then
\begin{equation}\label{eq:even-factorization}
 C_dP_d(t)
 =t^2(t^2-1)\sum_{j=0}^{r}b_j^{(d)}t^{2j}.
\end{equation}
In either parity, the positive sequence $\{b_j^{(d)}\}_{j=0}^{r}$ is strictly log-concave.  Consequently, among the parity-allowed coefficients of $P_d$, after omission of at most one zero, there is an initial block of negative coefficients followed by a block of positive coefficients.  The possible additional zero occurs exactly when $b_{j-1}^{(d)}=b_j^{(d)}$ for some $1\le j\le r$; in that case the sign transition is shifted by one position but remains unique.  Thus these coefficients have exactly one sign transition from negative to positive.
\end{theorem}

\begin{proof}
From \eqref{eq:hockey},
\begin{align*}
 (d-2)(d+1)!P_d(t)
 &=\prod_{\nu=-1}^{d-1}(t+\nu)
   -\prod_{\nu=-(d-1)}^{1}(t+\nu)\\
 &=t(t^2-1)\left\{
   \prod_{\nu=2}^{d-1}(t+\nu)
   -\prod_{\nu=2}^{d-1}(t-\nu)\right\}.
\end{align*}
Write $n=d-2$.  Since
\[
 \prod_{\nu=2}^{d-1}(t+\nu)
 =\sum_{k=0}^{n}E_{n-k}^{(d)}t^k,
 \qquad
 \prod_{\nu=2}^{d-1}(t-\nu)
 =\sum_{k=0}^{n}(-1)^{n-k}E_{n-k}^{(d)}t^k,
\]
the difference contains only even powers of $t$ when $n$ is odd and only odd powers when $n$ is even.  This yields \eqref{eq:odd-factorization} and \eqref{eq:even-factorization}.

It remains to control the sequence $b_j^{(d)}$.  Let
\[
 \rho_k:=\frac{E_k^{(d)}}{E_{k-1}^{(d)}}.
\]
Newton's inequalities for the positive numbers $2,3,\ldots,d-1$ imply that $\rho_k$ is strictly decreasing in $k$.  In either parity there is an integer $K$ such that $b_j^{(d)}=E_{K-2j}^{(d)}$.  Therefore
\begin{equation}\label{eq:b-ratio}
 \frac{b_j^{(d)}}{b_{j-1}^{(d)}}
 =\frac{1}{\rho_{K-2j+1}\rho_{K-2j+2}}.
\end{equation}
As $j$ increases, the two indices on the right decrease, so both $\rho$-factors increase.  Hence the ratio in \eqref{eq:b-ratio} strictly decreases with $j$.  Thus $\{b_j^{(d)}\}$ is strictly log-concave and its successive ratios can cross $1$ at most once.

For odd $d$, expansion of \eqref{eq:odd-factorization} gives the coefficient pattern
\[
 -b_0^{(d)},\quad
 b_0^{(d)}-b_1^{(d)},\quad\ldots,\quad
 b_{r-1}^{(d)}-b_r^{(d)},\quad b_r^{(d)}
\]
in degrees $1,3,\ldots,d$.  For even $d$, the same pattern occurs in degrees $2,4,\ldots,d$.  Since $b_j^{(d)}/b_{j-1}^{(d)}$ strictly decreases, the displayed differences can change sign at most once, from negative to positive; equality can occur at at most one index.  The first entry is negative and the last is positive, proving the claim.
\end{proof}

\begin{lemma}\label{lem:reciprocal-esym}
Let
\[
 y_\nu:=\frac1\nu\qquad(2\le\nu\le d-1),
 \qquad L_d:=\sum_{\nu=2}^{d-1}y_\nu=H_{d-1}-1.
\]
Then $e_1(y_2,\ldots,y_{d-1})=L_d$ exactly, and for every fixed integer $k\ge2$,
\begin{equation}\label{eq:reciprocal-esym-strong}
 e_k(y_2,\ldots,y_{d-1})
 =\frac{L_d^k}{k!}+O_k(L_d^{k-2}),
 \qquad d\to\infty.
\end{equation}
In particular, for every fixed $k\ge1$,
\begin{equation}\label{eq:reciprocal-esym-asymp}
 e_k(y_2,\ldots,y_{d-1})
 \sim\frac{(\log d)^k}{k!}.
\end{equation}
\end{lemma}

\begin{proof}
Write
\[
 p_j(d):=\sum_{\nu=2}^{d-1}y_\nu^j.
\]
Then $p_1(d)=L_d$, while for every $j\ge2$,
\begin{equation}\label{eq:power-sum-bound}
 0<p_j(d)\le\sum_{\nu=2}^{\infty}\nu^{-j}
 =\zeta(j)-1\le\zeta(2)-1.
\end{equation}
Also, since all $y_\nu$ are positive,
\begin{equation}\label{eq:esym-upper-bound}
 0\le e_r(y_2,\ldots,y_{d-1})\le\frac{L_d^r}{r!}
 \qquad(r\ge0),
\end{equation}
which follows by expanding $L_d^r$ and retaining the terms with distinct indices.

Newton's identities give, for $k\ge2$,
\begin{equation}\label{eq:newton-reciprocal}
 k e_k
 =L_d e_{k-1}
 +\sum_{j=2}^{k}(-1)^{j-1}p_j(d)e_{k-j}.
\end{equation}
We prove \eqref{eq:reciprocal-esym-strong} by induction beginning with $k=2$.  The base case follows from
$2e_2=L_d^2-p_2(d)$ together with \eqref{eq:power-sum-bound}.  For $k\ge3$, assume the assertion holds for $k-1$.  The first term on the right of \eqref{eq:newton-reciprocal} is
\[
 L_de_{k-1}
 =\frac{L_d^k}{(k-1)!}+O_k(L_d^{k-2}).
\]
By \eqref{eq:power-sum-bound} and \eqref{eq:esym-upper-bound}, the remaining sum is bounded in absolute value by
\[
 (\zeta(2)-1)
 \sum_{j=2}^{k}\frac{L_d^{k-j}}{(k-j)!}
 =O_k(L_d^{k-2}).
\]
Division by $k$ proves \eqref{eq:reciprocal-esym-strong}.  Finally $L_d=H_{d-1}-1\sim\log d$, which gives \eqref{eq:reciprocal-esym-asymp}.
\end{proof}

\begin{corollary}\label{cor:many-negative}
Let $N\ge1$ be fixed.  For all sufficiently large dimensions $d$ (in either parity), the profile $P_d$ has at least $N$ negative coefficients.  Consequently, for each such $d$, the Ehrhart polynomial $L_{R_{d,q}}(t)$ has at least $N$ negative coefficients for all sufficiently large $q$.
\end{corollary}

\begin{proof}
Let $n=d-2$ and $y_\nu=1/\nu$ for $2\le\nu\le d-1$.  The complementary identity for elementary symmetric functions gives
\[
 E_{n-k}^{(d)}=E_n^{(d)}e_k(y_2,\ldots,y_{d-1}).
\]
By Lemma~\ref{lem:reciprocal-esym}, for each fixed $k$,
\[
 e_k(y_2,\ldots,y_{d-1})
 \sim\frac{(\log d)^k}{k!}.
\]
For odd $d$ and each fixed $j\ge1$,
\[
 \frac{b_j^{(d)}}{b_{j-1}^{(d)}}
 =\frac{e_{2j}(y_2,\ldots,y_{d-1})}
        {e_{2j-2}(y_2,\ldots,y_{d-1})}
 \sim\frac{(\log d)^2}{(2j)(2j-1)}\longrightarrow\infty.
\]
For even $d$,
\[
 \frac{b_j^{(d)}}{b_{j-1}^{(d)}}
 =\frac{e_{2j+1}(y_2,\ldots,y_{d-1})}
        {e_{2j-1}(y_2,\ldots,y_{d-1})}
 \sim\frac{(\log d)^2}{(2j+1)(2j)}\longrightarrow\infty.
\]
Thus, for any prescribed $N$, the first $N-1$ successive differences $b_{j-1}^{(d)}-b_j^{(d)}$ are negative once $d$ is sufficiently large.  Together with the negative lowest-degree coefficient, this gives at least $N$ negative coefficients of $P_d$.  The conclusion for $L_{R_{d,q}}$ follows from coefficientwise convergence in Corollary~\ref{cor:q-limit}.
\end{proof}

\begin{proof}[Proof of Theorem~\ref{thm:main}]
Part \textup{(i)} follows from Proposition~\ref{prop:profile-parity} and Theorem~\ref{thm:one-switch}.  Part \textup{(ii)} follows from Corollary~\ref{cor:many-negative}.  Part \textup{(iii)} follows from Theorem~\ref{thm:residue-law} together with Corollary~\ref{cor:q-limit}.
\end{proof}

The residue-class law also gives exact finite-$q$ thresholds.  For the coefficient singled out in \cref{thm:sign-transition}, let $Q_d$ be the least integer for which that coefficient is negative for every $q\ge Q_d$.  Put $m=d-2$, and take $k=1$ for odd $d$ and $k=2$ for even $d$.  If
\[
 q^-_{d,a}:=\min\{q\ge1:q\equiv a\pmod m,\ [t^k](qP_d+\Psi_{d,a})<0\},
\]
then $[t^k]P_d<0$ implies
\begin{equation}\label{eq:Qd-finite}
 Q_d=1+\max_{0\le a<m}\max\{0,q^-_{d,a}-m\}.
\end{equation}
Thus $Q_d$ is obtained by a finite exact calculation from the residue corrections.

\begin{table}[ht]
\centering
\small
\begin{tabular}{c c c c c}
\toprule
$d$ & degree & $[t^k]P_d(t)$ & first negative $q$ & $Q_d$ \\
\midrule
3 & $k=1$ & $-1/6$ & 13 & 13 \\
4 & $k=2$ & $-1/24$ & 37 & 37 \\
5 & $k=1$ & $-1/45$ & 106 & 106 \\
6 & $k=2$ & $-11/720$ & 149 & 152 \\
7 & $k=1$ & $-1/140$ & 366 & 369 \\
8 & $k=2$ & $-223/30240$ & 402 & 402 \\
9 & $k=1$ & $-1/315$ & 896 & 896 \\
10 & $k=2$ & $-419/100800$ & 849 & 849 \\
\bottomrule
\end{tabular}
\caption{Exact thresholds from the residue-class affine law.  The first negative value may precede $Q_d$ because of residue-class oscillation.}
\label{tab:thresholds}
\end{table}

\begin{remark}\label{rem:Qd-growth}
The values in Table~\ref{tab:thresholds} do not determine a stable growth exponent for $Q_d$.  Indeed,
\[
 [t]P_d(t)\asymp-d^{-3}\quad(d\text{ odd}),
 \qquad
 [t^2]P_d(t)\asymp-\frac{\log d}{d^3}\quad(d\text{ even}),
\]
so an asymptotic law for $Q_d$ requires dimension-uniform control of $[t^k]\Psi_{d,a}$.  The oscillation at $d=6$ already shows the role of the correction term: the quadratic coefficient is negative at $q=149$, equal to $0$ at $q=150$, positive at $q=151$, and negative for every $q\ge152$.
\end{remark}

\section{Conclusion and open questions}\label{sec:conclusion}

Centered Bernoulli--Barnes coordinates expose positive local moments and signed geometric cancellation in Robins's vertex formula, while the Reeve enumeration yields the exact residue law $L_{R_{d,q}}=qP_d+\Psi_{d,a}$.  The slope polynomial has the parity symmetry $P_d(-t)=(-1)^dP_d(t)$, a unique negative-to-positive sign transition among its nonzero parity-allowed coefficients, and an initial negative block unbounded with $d$.  Natural problems are to extend the one-switch law to broader $\Delta(0,\mathbf q)$ families, determine the growth of the negative block, and obtain dimension-uniform residue estimates sufficient to analyze $Q_d$.

\end{document}